\documentclass[12pt]{article}
\usepackage{graphicx} 
\usepackage{amsmath,amssymb}
\usepackage{hyperref}
\usepackage{pdflscape}
\usepackage{xcolor}
\RequirePackage{natbib}

\renewcommand{\Pr}{{Pr}}

\begin{document}

\title{What is the {\em Value} of a $p$-Value?}
\author{Edsel A.\ Pe\~na \\ 
Department of Statistics \\ University of South Carolina \\ Columbia, SC 29208}
\date{\today}

\maketitle

\begin{abstract}
   In the spirit of the late-Professor Debabrata Basu, shortcomings of the usual manner of reporting $p$-values and decisions from statistical hypothesis tests are demonstrated via simple, contrived, and imagined situation. Enhancements to improve their information content are then proposed and illustrated. Through the framework introduced, novel methods for combining $p$-values or decisions from several studies are proposed in a meta-analysis situation.

\medskip


\medskip


\end{abstract}

\baselineskip=24pt

\section{D.\ Basu's Penchant for Simple Examples}
\label{sec: Basu}

When I was a graduate student in the Department of Statistics at Florida State University from 1982--1986 I was fortunate enough to take courses under Professor Debabrata Basu (of the famed Basu's Theorem, cf., \cite{Ghosh2002,CB:2001}). He was masterful in coming up with simple and illustrative situations that clearly clarify certain concepts or ideas. For example, to explain the Conditionality Principle, which is about conditioning on ancillary statistics, he posed the following situation: A study to estimate a parameter $\theta$ is to be performed either in New York or in California, but not both. If performed in New York, one observes $X_1, X_2, \ldots, X_{25}$ which are independent and identically distributed (IID) from a $N(\theta,\sigma = 10)$, whereas if performed in California, one observes $Y_1, Y_2, \ldots, Y_{25}$ which are IID from a $N(\theta,\sigma = 100)$. To decide where to perform the experiment, a fair coin is to be tossed, and if it lands Head ($Z=1$), the experiment will be in New York; whereas, if it lands Tail ($Z=0$), the experiment will be performed in California. The estimator of $\theta$ is 
$$\hat{\theta} = \bar{X} I\{Z=1\} + \bar{Y} I\{Z=0\},$$
where $\bar{X} = \sum_{i=1}^{25} X_i/25$ and $\bar{Y} = \sum_{j=1}^{25} Y_j/25$ are the sample means of the $X_i$s and $Y_j$s, respectively.
The question Professor Basu then posed is {\em how to assess the standard error of the estimate?} Should it be computed {\em conditionally} on the observed value of $Z$, or should it be computed {\em unconditionally} on $Z$, that is, taking into account that the experiment could have been performed in either New York or California. Observe that if conditionally, then the standard error of $\hat{\theta}$ will be
$$SE(\hat{\theta}|Z) = \left\{
\begin{array}{cc}
\frac{10}{\sqrt{25}} = 2 & \mbox{if $Z=1$} \\
\frac{100}{\sqrt{25}} = 20 & \mbox{if $Z=0$}
\end{array}
\right.;$$
while, if unconditionally, then the standard error of $\hat{\theta}$ will be
$$SE(\hat{\theta}) = \sqrt{\frac{1}{2}\frac{10^2}{25} + \frac{1}{2}\frac{100^2}{25}} = 14.21267.$$
Whichever method is chosen will have a significant impact on the conclusions that will be made, such as if one has to construct a confidence interval for $\theta$. However, it is evidently clear and logical, that in this situation one ought to {\em apply} the Conditionality Principle, hence must assess the standard error conditionally on the value of $Z$, (or where the experiment is performed), which is ancillary with respect to the parameter $\theta$.

It is in the spirit of Professor Basu's penchant for simple and illustrative examples, possibly imagined, that this pedagogical paper is written to better understand statistical hypothesis testing using $p$-values and the ``reject/fail-to-reject the null hypothesis'' approach. The use and misuse of $p$-values have elicited many papers, some supportive and others against, during the past two decades, possibly catalyzed by John Ionnadis paper \cite{Ion05} titled ``Why most research findings are false,'' which contains in particular the passage:
\begin{quote}
{\em ... the high rate of nonreplication (lack of confirmation) of research discoveries is a consequence of the convenient, yet ill-founded strategy of claiming conclusive research
findings solely on the basis of a single study assessed by formal statistical significance, typically for a $p$-value less than $0.05$.}
\end{quote}
The attacks on the use of $p$-values were further highlighted when the editors of a psychology journal banned the use of $p$-values in their journal \cite{TraMar15}.  Many papers dealing with $p$-values, some against and others supportive, were then published including \cite{Nuz15,Bak16,WasLaz16,McShane_Gal_2017,SzuIoa17,Gre19,KufWal19,WasSchLaz19,McSGalGelRobTac19,Mayo2022Statistical} and the many references in these papers. Other important published works related to null hypothesis significance testing and $p$-values are \cite{ziliak2008cult,NASReport2019,Plumper_Neumayer_2026}.

\section{Review of Basic Elements of STH}
\label{sec: test function}

First, we review basic concepts in statistical hypothesis testing (STH). Consider the situation where there is parameter $\theta$ of interest that could take either the value $\theta_0$ or $\theta_1$, with $\theta_1 > \theta_0$. A decision needs to be made whether the null hypothesis $H_0: \theta=\theta_0$ or the alternative hypothesis $H_1: \theta=\theta_1$ is true. This simple versus simple hypotheses testing problem may actually be arising from the composite versus composite hypotheses testing problem $H_0^*: \theta \le \theta_0$ versus $H_1^*: \theta > \theta_0$. The value $\theta_0$ may represent the status quo, whereas $\theta_1$ may represent the smallest value of $\theta$ that is deemed {\em practically} different from $\theta_0$. An experiment will be performed leading to a random sample $\mathbf{X} = (X_1,X_2,\ldots,X_n)$ which are IID from $N(\theta,\sigma)$ with the standard deviation $\sigma$ known. The goal is to decide between $H_0$ and $H_1$ based on the realization $\mathbf{x} = (x_1,x_2,\ldots,x_n)$ of $\mathbf{X}$. In this case, the sample space of $\mathbf{X}$ is $\mathfrak{X} = \Re_n$.

A (non-randomized) decision or test function is a (measurable) mapping $\delta: \mathfrak{X} \rightarrow \{0,1\}$ such that $\delta(\mathbf{x}) = 1(0)$ means $H_0$ is rejected (not rejected). The size of a test function $\delta$ is 
$$\mbox{Size}(\delta) \equiv \gamma(\delta) = E_0[\delta(\mathbf{X})] = \Pr_0\{\mbox{reject $H_0$}\},$$
while its power is 
$$\mbox{Power}(\delta) \equiv \pi(\delta) = E_1[\delta(\mathbf{X})] = \Pr_1\{\mbox{reject $H_0$}\},$$
where $E_0(\cdot) (\Pr_0)$ and $E_1(\cdot) (\Pr_1)$  are the expectation (probability) operators under $H_0$ and $H_1$, respectively. For an $\alpha \in [0,1]$, the test function $\delta$ is said to be of level of significance (LoS) $\alpha$ if $\gamma(\delta) \le \alpha$.

A test function $\delta^*$ is said to be a level-$\alpha$ most powerful (MP-$\alpha$) if for any other $\alpha$-level test function $\delta$, $\pi(\delta^*) \ge \pi(\delta)$. Then, by the Neyman-Pearson Lemma (cf., \cite{NeyPea33,CB:2001}), the MP-$\alpha$ test of $H_0: \theta=\theta_0$ versus $H_1: \theta=\theta_1$ is given by
$$\delta(\mathbf{X};\theta_0,\theta_1,n,\alpha) =
I\left\{\bar{X} \ge \theta_0 + z_\alpha \frac{\sigma}{\sqrt{n}}\right\}
$$
where $\bar{X} = \sum_{i=1}^n X_i/n$ is the sample mean, and $z_\alpha = \Phi^{-1}(1-\alpha)$ with $\Phi(\cdot)$ and $\Phi^{-1}(\cdot)$ are the standard normal distribution and quantile functions, respectively, and $I\{\cdot\}$ denotes indicator function.  Later we will also use the function $\phi(\cdot) = \Phi^\prime(\cdot)$, the standard normal density function. This is the Neyman-Pearson framework of statistical hypothesis testing \cite{NeyPea33}.

Given a realization of $\bar{X}$, denoted by $\bar{x}$, the associated $p$-value is
$$p = p(\mathbf{x};\theta_0,\sigma,n) = \Pr\{\bar{X} \ge \bar{x} | \theta = \theta_0\} = 1 - \Phi\left(\frac{\bar{x} - \theta_0}{\sigma/\sqrt{n}}\right).$$
The $p$-value was first introduced by Karl Pearson in the context of chi-square goodness-of-fit testing and it was further developed and modernized by Ronald Fisher \cite{Fish:1925}). It serves as a measure of agreement (or disagreement) of the observed sample data with the null model ($H_0$). In null hypothesis significance testing (NHST), if the $p$-value is smaller than a preset LoS value $\alpha$, usually set to $\alpha = .05$, then it is concluded that $H_0$ does not hold true.
The $p$-value is in fact a realization of the $P$-statistic associated with a test function $\delta$, a random variable, defined via
$$P(\mathbf{X};\theta_0,\sigma,n) = \inf\{\alpha \in [0,1]: \delta(\mathbf{X};\theta_0,\theta_1,n,\alpha) = 1\}.$$
That is, $P(\mathbf{X};\theta_0,\sigma,n)$ is the smallest LoS that will lead to rejection of $H_0$. 
In particular, we have for $\alpha \in (0,1)$, that
\begin{eqnarray*}
 \{P(\mathbf{X};\theta_0,\sigma,n) \le \alpha\} & = & \{\delta(\mathbf{X};\theta_0,\theta_1,n,\alpha) = 1\} =
  \left\{\bar{X} \ge \theta_0 + z_\alpha \frac{\sigma}{\sqrt{n}}\right\}. 
\end{eqnarray*}
Observe that the $P$-statistic, aside from being dependent on the particular test being used, technically depends on $\theta_1$ in a benign manner since $\theta_1$ determines when the test $\delta$ equals 1 or 0 (equivalently, $\theta_1$ plays a role in determining the `more extreme' values compared to the observed $\bar{x}$).
The MP $\alpha$-level test of $H_0$ versus $H_1$ could then be expressed in terms of the $P$-value statistic as follows:
$$\delta(\mathbf{X};\theta_0,\theta_1,n,\alpha) = I\{P(\mathbf{X};\theta_0,\sigma,n) \le \alpha\}.$$
We are also able to obtain the distribution of $P(\mathbf{X};\theta_0,\sigma,n)$ under $H_0$ and $H_1$:
\begin{eqnarray*}
  & \Pr_0\{P(\mathbf{X};\theta_0,\sigma,n) \le \alpha\}  =  \alpha; & \\
  & \Pr_1\{P(\mathbf{X};\theta_0,\sigma,n) \le \alpha\}  =  \pi(\theta_1;\theta_0,\sigma,n,\alpha) = 1 - \Phi\left[z_\alpha - \frac{\sqrt{n}(\theta_1 - \theta_0)}{\sigma}\right]. &
\end{eqnarray*}
The mapping
$$\rho \equiv \{\alpha \mapsto \rho(\alpha;\theta_0,\theta_1,\sigma,n) = \pi(\theta_1;\theta_0,\sigma,n,\alpha), \alpha \in [0,1]\},$$
is the receiver operating characteristic (ROC) function of the decision or stochastic process 
$$\Delta \equiv \{\delta(\mathbf{X};,\alpha,\theta_0,\theta_1,\sigma,n): \alpha \in [0,1]\}.$$ 
It follows that, under $H_0$, $P(\mathbf{X};\theta_0,\sigma,n)$ has a standard uniform distribution whose density is $f_P(p|\theta=\theta_0) = I\{0 \le p \le 1\}$; while, under $H_1$, its density function is
$$f_P(p|\theta=\theta_1) = \rho^\prime(\alpha;\theta_0,\theta_1,\sigma,n) =  \frac{\phi\left[z_p - \frac{\sqrt{n}(\theta_1 - \theta_0)}{\sigma}\right]}{\phi(z_p)} = \exp\{\nu(z_p - \nu/2)\}$$
where the derivative of $\rho$ is with respect to $\alpha$ and with $\nu = \sqrt{n}(\theta_1-\theta_0)/\sigma$, a standardized effect size. Let $\Lambda_P$ be the log-likelihood ratio when given $p$. Since $f_P(p|\theta=\theta_0) = I\{0 \le p \le 1\}$, this equals
$$\Lambda_P(p) = \log f_P(p|\theta=\theta_1) = \log\rho^\prime(p;\theta_0,\theta_1,\sigma,n)  = \nu\left(z_p - \frac{\nu}{2}\right).$$
Larger (smaller) values of $\Lambda_P(p)$ indicate more (less) support for $H_1$.

Let us also denote by $D$ the decision using $\delta$, so that $D = \delta(\mathbf{X};\theta_0,\theta_1,\sigma,n,\alpha)$. Then, for the LoS $\alpha$ that is used, we have the following conditional distributions:
$$D|(\theta,\alpha) \sim \left\{
\begin{array}{ccc}
Ber(\alpha) & \mbox{if} & \theta = \theta_0 \\
Ber(\pi(\theta_1;\theta_0,\sigma,n,\alpha)) & \mbox{if} & \theta = \theta_1
\end{array}
\right.,$$
where $Ber(\kappa)$ is the Bernoulli distribution with parameter or success probability $\kappa \in [0,1]$.
Consequently, the log-likelihood ratio based on $D=d$, for the chosen LoS $\alpha$, is
\begin{eqnarray*}
\Lambda_D(d;\theta_1,\theta_0,\sigma,n,\alpha) & = &
d \log \left[\frac{\pi(\theta_1;\theta_0,\sigma,n,\alpha)}{\alpha}\right] + (1-d) \log\left[\frac{1 - \pi(\theta_1;\theta_0,\sigma,n,\alpha)}{1-\alpha}\right] \\
& = & d \log\left[\frac{\pi(\theta_1;\theta_0,\sigma,n,\alpha)}{1 - \pi(\theta_1;\theta_0,\sigma,n,\alpha)} \frac{1-\alpha}{\alpha}\right] + \log\left[\frac{1 - \pi(\theta_1;\theta_0,\sigma,n,\alpha)}{1-\alpha}\right].
\end{eqnarray*}
Thus,
\begin{displaymath}
\Lambda_D(d;\theta_1,\theta_0,\sigma,n,\alpha)  = 
\left\{
\begin{array}{ccc}
\log\left[1 + \frac{\pi(\theta_1;\theta_0,\sigma,n,\alpha) - \alpha}{\alpha}\right] & \mbox{if} & d=1 \\
\log\left[1 - \frac{\pi(\theta_1;\theta_0,\sigma,n,\alpha) - \alpha}{1-\alpha}\right] & \mbox{if} & d=0 
\end{array}
\right..
\end{displaymath}
Since for an MP (more generally, any unbiased) test function we must have $\pi(\theta_1;\theta_0,\sigma,n,\alpha) \ge \alpha$, we will therefore have $\Lambda_D(d=1;\theta_1,\theta_0,\sigma,n,\alpha) \ge 0$, while $\Lambda_D(d=0;\theta_1,\theta_0,\sigma,n,\alpha) \le 0$. As such, for either $d=0$ or $d=1$, the magnitude of $\Lambda_D(d;\theta_1,\theta_0,\sigma,n,\alpha)$ is a reflection of the power of the $\alpha$-level test function relative to the test function that {\em always} rejects $H_0$ with probability $\alpha$. As an interpretation of the value of $\Lambda_D(d;\theta_1,\theta_0,\sigma,n,\alpha)$, the larger the magnitude of its value, the more indicative of the higher quality of the test function, hence more trust on the decision $d$ made by the test function. In a sense, it is a {\em one-number summary} of the quality of the test function, instead of the two-number summary $(\alpha,\pi(\theta_1;\theta_0,\sigma,n,\alpha))$. It serves an analogous purpose for a test function as the standard error does for an estimator.

\section{The Situation}
\label{sec: situation}

Consider now the following hypothetical and imagined situation. Four research teams from different places (e.g., universities or research companies) in the country will each perform their own independent experiment to decide between $H_0: \theta = \theta_0$ and $H_1: \theta = \theta_1$. Some research teams will have more resources (think of Alphabet, the parent company of Google, versus some state university), hence could use a larger sample size $n$ and possibly have better measuring equipments or personnel leading to a smaller $\sigma$. In addition, not all of the research teams will agree to use the same LoS $\alpha$ in making their decision, for why should they be compelled to use the same $\alpha$, say the oft-used $\alpha = .05$, a value which is not {\em carved} on stone tablets? However, each research team's $\alpha$-level is determined before the performance of their own experiment to avoid one possible source of $p$-hacking \cite{WasLaz16}. 

Let us suppose that the profiles of the experiments for these four teams are as in Table \ref{profiles of teams}. The profile description of `liberal' is meant to connote the impression that the team is more prone to rejecting $H_0$ (i.e., more of a risk-taker), whereas `conservative' means that it is more averse to rejecting $H_0$ (i.e., risk-averse). The adjectives `conservative' and `liberal' are used here to describe the research teams, not the test function. (Recall that  we use the adjective `anti-conservative' or `liberal' for a test function if the achieved level of a supposedly $\alpha$-level test is in fact greater than $\alpha$.) Let us also suppose that $\theta_0 = 0$ and $\theta_1 = 20$ (for now), and each team will observe $X_1,X_2,\ldots,X_n$ which are IID from $N(\theta,\sigma)$ with their $n$ and $\sigma$ as indicated in Table \ref{profiles of teams}. 
Based on the results of their experiments, each of the research teams then reports their observed $p$-value and their decision on $H_0: \theta = 0$ versus $H_1: \theta = 20$ using {\em their} chosen $\alpha$ level. Assume that these $p$-values and decisions are summarized in Table \ref{pvalue and decision}.

\begin{table}[h]
\caption{Profiles of each of the research teams and their experimental parameters, together with the observed sample mean in their experiment.}
\label{profiles of teams}
\begin{center}
\begin{tabular}{|c|c|c|c|c||c||} \hline\hline
Research Team & $n$ & $\sigma$ & $\alpha$ & Research Team Profile & Observed $\bar{x}$ \\ \hline\hline
Team 1 & 30 & 100 & .10 & Ordinary, Old, and Liberal & 37.496 \\
Team 2 & 50 & 50 & .05 & Resourced, New, and Compliant & 14.522  \\
Team 3 & 100 & 75 & .01 & Endowed, Modern, and Conservative & 10.055 \\
Team 4 & 50 & 75 & .10 & Resourced, Modern, and Liberal & 14.221 \\ \hline\hline
\end{tabular}
\end{center}
\end{table}

\begin{table}[h]
\caption{Observed $p$-value and decision on $H_0$ versus $H_1$ for each of the research teams. Also included is the value of $\nu = \sqrt{n}(\theta_1-\theta_0)/\sigma$, the standardized effect size, for each of the teams.}
\label{pvalue and decision}
\begin{center}
\begin{tabular}{|c|c|c|c|c||c||c||} \hline\hline
Research Team & $n$ & $\sigma$ & $\alpha$ & $\nu = {\sqrt{n}(\theta_1-\theta_0)}/{\sigma}$ & $p$-value & Decision ($d$) \\ \hline\hline
Team 1 & 30 & 100 & .10 & 1.095 & .02 & 1 (reject $H_0$) \\
Team 2 & 50 & 50 & .05 & 2.828 & .02 & 1 (reject $H_0$)  \\
Team 3 & 100 & 75 & .01 & 2.667 & .09 & 0 (fail to reject $H_0$) \\
Team 4 & 50 & 75 & .10 & 1.885 & .09 & 1 (reject $H_0$) \\ \hline\hline
\end{tabular}
\end{center}
\end{table}

{\em What to make of these $p$-values and decisions?} Observe that although Team 1 and Team 2 both have observed $p$-values equal to 0.02 and declare the same reject $H_0$ decisions, and Team 3 and Team 4 both have observed $p$-values equal to 0.09 but with different declared decisions, it seems intuitively clear that their observed $p$-values contain different information about the problem at hand. This is also the case with the `reject $H_0$' decisions based on their pre-chosen $\alpha$-values for Teams 1, 2, and 4. Should one trust more the `fail to reject $H_0$' decision of Team 3 over the three `reject $H_0$' decisions from the other teams?

Hence the rhetorical manuscript title: ``What is the {\em Value} of the $p$-Value?'' How do we demonstrate the differing information contents of the observed $p$-values, and how do we assess the trustworthiness of the decisions made, and the differing decisions of Teams 1, 2, and 4 (which all rejected $H_0$) and that of Team 3 (which failed to reject $H_0$)? Which, for instance, among the four $p$-values is most informative about the problem at hand? Is the relative order of informativeness of the $p$-values dependent on the value of $\theta_1$, noting that the $p$-values do {\bf not} change provided the chosen $\theta_1$ is greater than $\theta_0)$? Which among the four decisions could be deemed most trustworthy or reliable and does the order of trustworthiness dependent on the value of $\theta_1$?
In addition, if we have to combine the four observed $p$-values, how should it be done and how do we interpret such a combined $p$-value, a meta-analytic question? How do we combine the four decisions to come up with one decision about $H_0$ and $H_1$ for a given {\em global} LoS in light of the LoS values chosen by each of the teams?

We point out that in many published research papers in many disciplines, it is usually {\em only} the $p$-value or the decision made, together with the $\alpha$ used, about $H_0$ and $H_1$ that are reported. This common practice seems akin to only reporting an estimate of a parameter {\em without} including a value quantifying the uncertainty of the estimate, which usually is an estimate of the standard error of the estimator, e.g., for the sample mean estimator $\bar{X}$ of the population mean, it will be $S/\sqrt{n}$ with $S$ the sample standard deviation.

\section{Proposed Resolutions and Interpretations}
\label{sec: resolution}

In this paper we highlight a proposal in \cite{pena2026search} on how to provide more information about the $p$-value and the decision $d$ that is made in a statistical hypothesis test when the decision-maker has the freedom to choose his/her LoS $\alpha$. In \cite{pena2026search}, which also considers Bayesian updating, sequential learning, the impact of publication bias, and a new approach to sample size determination, the framework was quite abstract and general, so here we apply the ideas in that paper to the specific and concrete situation mentioned in Section \ref{sec: situation}.

Examining Table \ref{pvalue and decision}, it is evident that simply reporting the $p$-value does not provide the most information and it could even mislead. Instead, we propose that one would be better off reporting the value of $\Lambda_P(p)$, the log-likelihood function associated with the value of $p$, or to report {\bf both} $(p,\Lambda_P(p))$. Large positive values of $\Lambda_P(p)$ is indicative of more support for $H_1$, while large negative values will be indicative of more support for $H_0$. Note that it is possible for $p$ to be very small, which ordinarily may seem to indicate that the datais more supportive of $H_1$, {\em but} if the value of $\Lambda_P(p)$ is close to zero or negative, then this will indicate that the data may not be supportive of $H_1$ after all. 

In Table \ref{pvalue and decision with log-likelihoods} we included the values of $\Lambda_P(p)$ and $\Lambda_D(d)$ aside from $p$, $d$, and $\alpha$. Looking at the columns of the $p$-value and $\Lambda_P(p)$, one could conclude that the four experiments and their results could be ordered in terms of their support for $H_1$, with $A > B$ meaning that $A$ is more supportive than $B$, according to the following ordering:
$$\mbox{Team 2} > \mbox{Team 1} > \mbox{Team 4} > \mbox{Team 3}.$$

\begin{table}[h]
\caption{Observed $p$ and decision $d$ on $H_0$ versus $H_1$ for each of the research teams, together with the log-likelihood ratio values given the $p$-value and the decision $d$.}
\label{pvalue and decision with log-likelihoods}
\begin{center}
\begin{tabular}{||c||c|c|c|c||c|c||c|c||} \hline\hline
Research Team & $n$ & $\sigma$ & $\alpha$ & $\nu$ & $p$-value  & $\Lambda_P(p)$ & Decision ($d$) & $\Lambda_D(d)$ \\ \hline\hline
Team 1 & 30 & 100 & .10 & 1.095 & .02 & 1.6497 & 1 & 1.4496  \\
Team 2 & 50 & 50 & .05 & 2.828 & .02  &  1.8088 & 1 & 2.8698   \\
Team 3 & 100 & 75 & .01 & 2.667 & .09 & 0.0197 & 0 & -0.9928  \\
Team 4 & 50 & 75 & .10 & 1.885 & .09 & 0.7503 & 1 & 1.9838  \\ \hline\hline
\end{tabular}
\end{center}
\end{table}

On the other hand, when reporting the decision $d$ based on the test performed, we recommend that aside from $(\alpha,d)$, one should also report the log-likelihood value $\Lambda_D(d)$ associated with $d$. Large positive values of $\Lambda_D(d=1)$ indicates that more trust could be placed on the decision to `reject $H_0$'; whereas, a large negative value of $\Lambda_D(d=0)$ indicates that the decision to `fail to reject $H_0$' is trustworthy. In contrast, a small positive value of $\Lambda_D(d=1)$ means that the `reject $H_0$' decision is not reliable; whereas, a small negative value of $\Lambda_D(d=0)$ means that the `fail to reject $H_0$'  decision is not reliable. Recall that $\Lambda_D(d)$ already incorporates the chosen value of $\alpha$. Considering the last two columns in Table \ref{pvalue and decision with log-likelihoods}, together with the column of the chosen $\alpha$-values, the results of the four teams based on $(\alpha, d, \Lambda_D(d))$ leads to an ordering of trustworthiness of their specific decisions given by
$$\mbox{Team 2} > \mbox{Team 4} > \mbox{Team 1} > \mbox{Team 3}.$$
It is interesting to compare, for instance, Team 1 and Team 4. Team 4 clearly has a better experiment since it has a larger sample size and it has a smaller measurement error $\sigma$ than Team 1, and its standardized effect size $\nu$ is larger. Both teams decide using the same LoS value of $\alpha = 0.10$ and both ends up deciding in favor of $H_1$. Using the value of $\Lambda_D(d)$, one could say that the `reject $H_0$' decision of Team 4 is more trustworthy than the `reject $H_0$' decision of Team 1. Comparing Team 2 and Team 4, which both use the same sample size, but with Team 2 having a smaller measurement error ($\sigma = 50$ versus $\sigma=75$), and with the teams using different LoS $\alpha$-values ($\alpha = .05$ for Team 2 versus $\alpha=.10$ for Team 4), the `reject $H_0$' decision of Team 2 is more trustworthy than the `reject $H_0$' decision of Team 4 based on their $\Lambda_D(d)$. Observe that Team 4 rejected $H_0$ since its preset $\alpha = 0.10$ while its $p$-value is 0.09. Finally, Team 3 adopted a more stringent LoS value of $\alpha = 0.01$ and ended up `failing to reject $H_0$' (that is, $d=0$) since its $p = 0.09$. Considering that its $\Lambda_D(d=0) = -0.99$, this indicates that Team 3's decision `not to reject $H_0$', based on its chosen LoS of $\alpha = 0.01$, is moderately trustworthy.

These discussions and interpretations demonstrate that also reporting $\Lambda_P(p)$ and $\Lambda_D(d)$, instead of just reporting $p$ or $(\alpha,d)$, respectively, will provide important additional information about the decision problem and the actions taken. Just solely reporting $p$ or $(\alpha,d)$ could potentially lead to misleading conclusions.

\section{Impact of Effect Size}
\label{sec: effect size}

\begin{figure}[h]
\caption{Plots of $\theta_1 \mapsto \Lambda_P(p;\theta_0,\theta_1,\sigma,n)$ (left panel) and $\theta_1 \mapsto \Lambda_D(d;\theta_0,\theta_1,\sigma,n,\alpha)$ (right panel) with respect to $\theta_1$ for the four teams given their observed values of $p$, $d$, $n$, $\sigma$, and their chosen LoS $\alpha$, for testing $H_0: \theta = 0$ versus $H_1: \theta = \theta_1$.}
\label{fig: log-likelihood plots}
\centering
\begin{tabular}{cc}
\includegraphics[width=.45\textwidth]{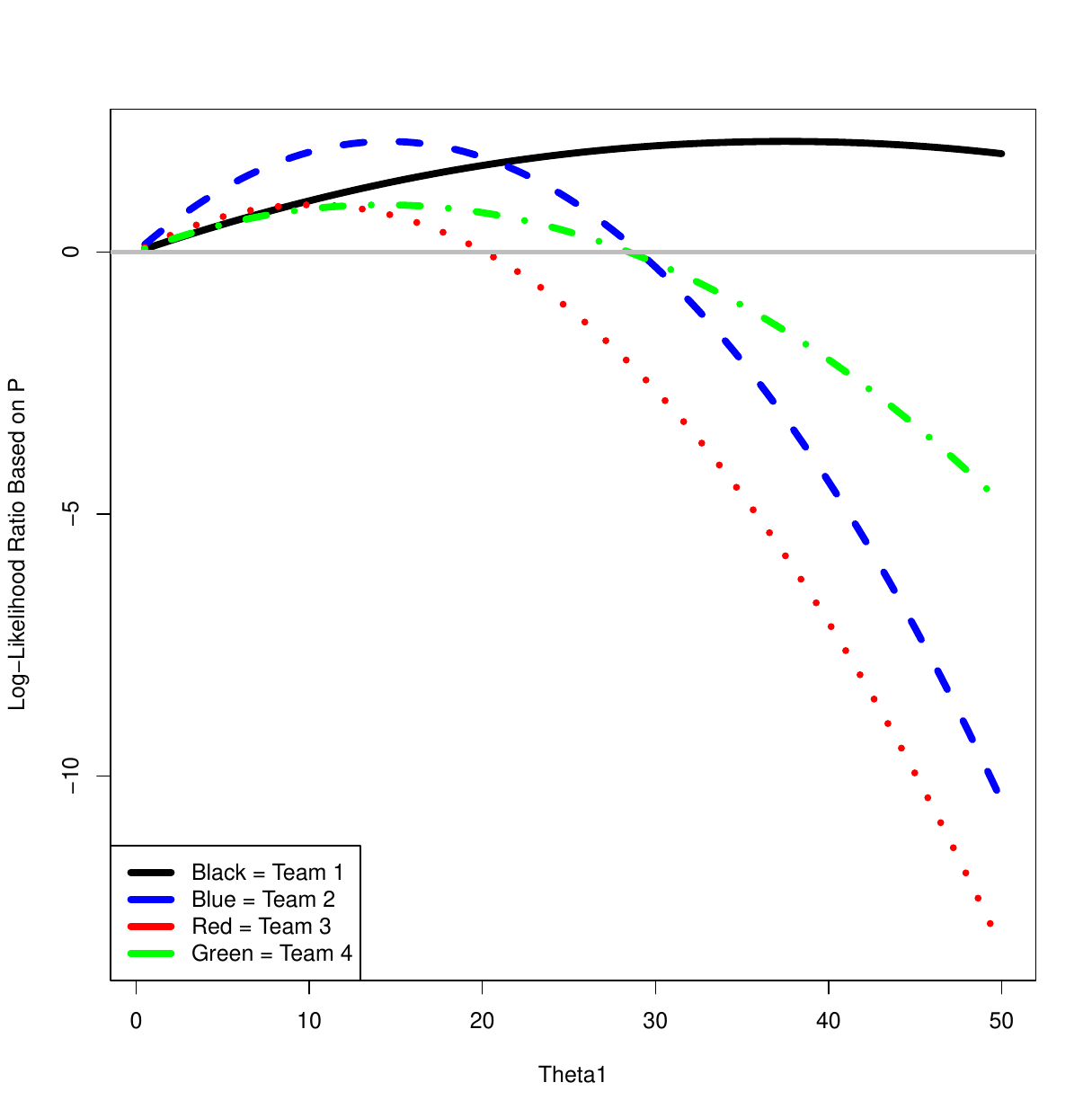} &
\includegraphics[width=.45\textwidth]{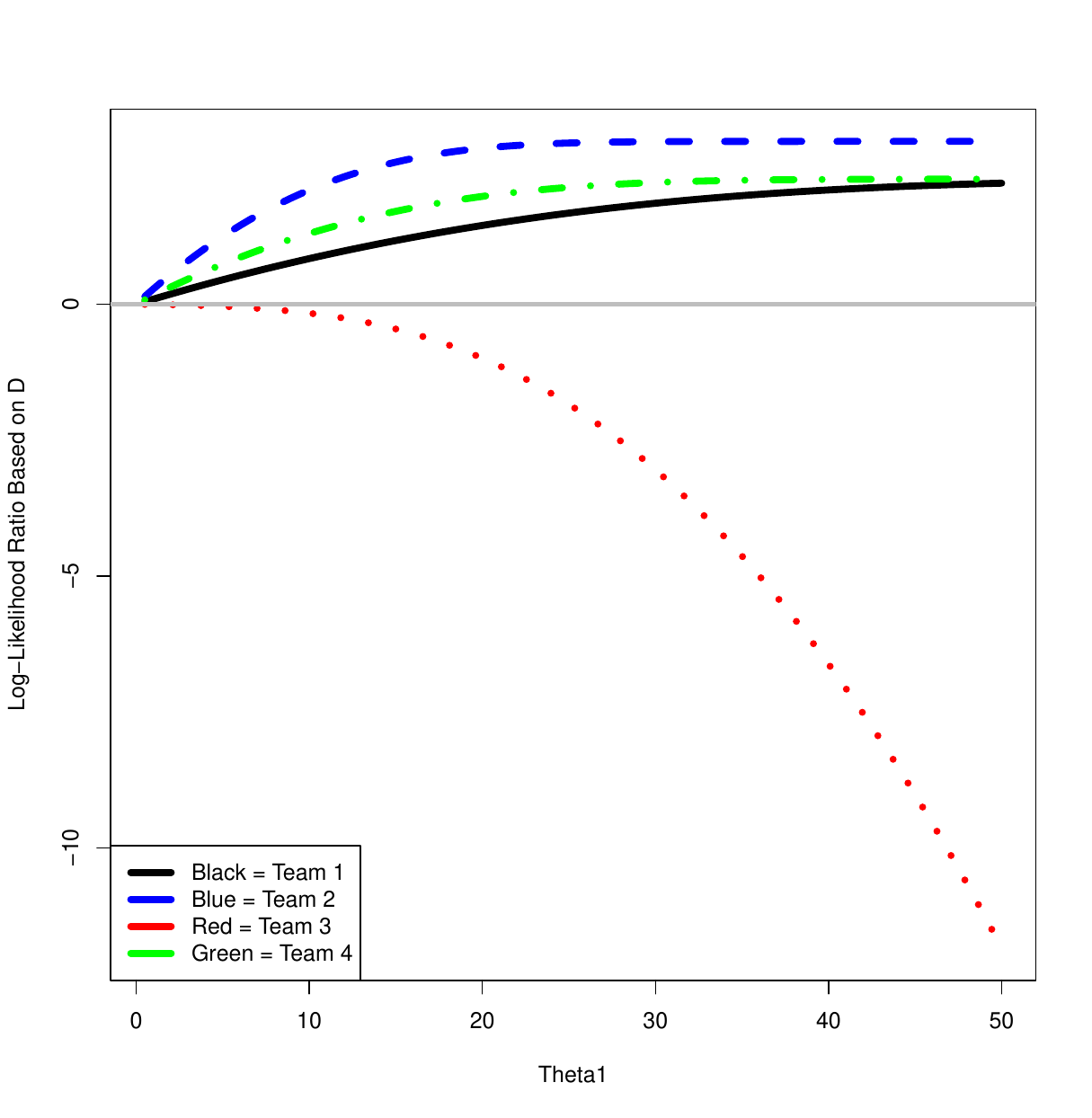}
\end{tabular}
\end{figure}

In the preceding section, we considered the case where $\theta_1 = 20$. Let us next consider the impact of the value of $\theta_1$ relative to $\theta_0$. The difference $\theta_1-\theta_0$ is referred to as the {\em effect size}. Given an $n$ and a $\sigma$ we  defined the standardized effect size to be
$$\nu \equiv \nu(\theta_1) \equiv \nu(\theta_0,\theta_1,\sigma,n) =  \frac{\sqrt{n}(\theta_1-\theta_0)}{\sigma}.$$
The likelihood ratio functions $\Lambda_P(p;\theta_0,\theta_1,\sigma,n)$ and $\Lambda_D(d;\theta_0,\theta_1,\sigma,n,\alpha)$ could be expressed in terms of $\nu$ as follows, where we recall that $z_\alpha = \Phi^{-1}(1-\alpha)$:
$$\Lambda_P(p;\nu) = \nu \left(z_p - \frac{\nu}{2}\right);$$
and
$$\Lambda_D(d;\nu,\alpha) = 
\left\{
\begin{array}{ccc}
\log\left[\frac{1-\Phi(z_\alpha - \nu)}{\alpha}\right] & \mbox{if} & d=1 \\
\log\left[\frac{\Phi(z_\alpha - \nu)}{1-\alpha}\right] & \mbox{if} & d=0
\end{array}
\right..$$
Based on these functions, we are able to obtain the plots of these likelihood ratio functions with respect to $\theta_1$ for each of the teams by evaluating $\Lambda_P(p;\nu(\theta_1))$ and $\Lambda_D(d;\nu(\theta_1),\alpha)$ at $\nu(\theta_1) = \sqrt{n}(\theta_1-\theta_0)/\sigma$. The resulting plots are provided in Figure \ref{fig: log-likelihood plots}.

The observed behaviors of these likelihood ratio functions could actually be gleaned from the functions in terms of $\nu$. Looking at the plots of $\theta_1 \mapsto \Lambda_P(p;\theta_0,\theta_1,\sigma,n)$, we observe that first the function increases above 0 (here note that for all four teams, their observed $p$-values are all less than .5), and then it starts decreasing  as $\theta_1$ increases, equivalently as $\nu$ increases. This is a general behavior by examining the mapping $\nu \mapsto \Lambda_P(p;\nu)$. For a {\em fixed observed $p$} and since $\nu > 0$, if $p \ge .5$, then $z_p = \Phi^{-1}(1-p) \le 0$, so $\Lambda_p(p;\nu) \le 0$, and as $\nu$ increases to $\infty$, then $\Lambda_P(p;\nu)$ will diverge to $-\infty$; while if $p < .5$, then $z_p > 0$, so $\Lambda_p(p;\nu)$ will first increase above zero, but then starts decreasing and diverging to $-\infty$ as $\nu$ increases from $2z_p$ to $\infty$. Since large negative values of $\Lambda_P(p;\nu)$ indicate more support for $H_0$, then as the standardized effect size $\nu$ increases, the observed $p$-value (recall that this is not changing as $\nu$ changes) will provide more and more support for $H_0$ since $\Lambda_P(p;\nu)$ will become negatively larger. As such, one could {\em have} an observed $p$-value that is very, very small, say $p = .0001$, which we would ordinarily think as being supportive of $H_1$, but {\em if} the effect size or the standardized effect size is large, this may {\em not} be at all supportive of $H_1$! {\bf The moral is that one could not just look at the magnitude of the observed $p$-value to conclude support or non-support for $H_1$ without taking into consideration the value of $\Lambda_P(p)$.}

Next, consider the plot of $\theta_1 \mapsto \Lambda_D(d;\theta_0,\theta_1,\sigma,n,\alpha)$ in the second plot panel of Figure \ref{fig: log-likelihood plots} where $(\theta_0,\sigma,n,\alpha)$ are held fixed. Observe that for Teams 1, 2, and 4, where the decisions were `reject $H_0$,' the curves are all greater than zero (note that since $d=1$, then $\Lambda_D(d=1;\theta_0,\theta_1,\sigma,n,\alpha)$ will always be positive) and increasing, but have finite asymptotes. For Team 3, on the other hand, where the decision is `fail to reject $H_0$,' the value of $\Lambda_D(d=0;\theta_0,\theta_1,\sigma,n,\alpha)$ is immediately negative (note that since $d=0$, it will always be negative) and diverges to $-\infty$ as $\theta_1 \rightarrow \infty$. 

Again these are general behaviors by considering the mapping $\nu \mapsto \Lambda_D(d;\nu,\alpha)$. We observe that, for the fixed LoS $\alpha \in (0,1)$, if $d = 1$, then over $\nu \in (0,\infty)$, 
$$\Lambda_D(d=1;\nu,\alpha) = \log\left[\frac{1-\Phi(z_\alpha - \nu)}{\alpha}\right]$$
will increase from 0 to $\lim_{\nu \rightarrow \infty} \Lambda_D(d=1;\nu,\alpha) = -\log\alpha$, the value of the asymptote. This upper bound ($-\log\alpha$), a positive value, restricts the amount of information that one could obtain from an observed `reject $H_0$' ($d=1$) decision based on the chosen LoS $\alpha$. If the LoS $\alpha$ is chosen to be quite small, say from $\alpha = .05$ to $\alpha = .001$, then this will increase the amount of information that one could get from `reject $H_0$' decision, since the asymptote will increase from 2.9957 to 6.9077. Of course, when $\alpha$ is made quite small, then the chances of observing $d = 1$ also becomes smaller. On the other hand, one may choose an LoS value $\alpha$ that is large, say $\alpha = 0.80$, for why not, it is after all the experimenter's choice! Then, there is a very high chance that a $d = 1$ (a `reject $H_0$' decision) will be observed, but then the asymptote is quite small, which implies that one could not place high trust on such a `reject $H_0$' decision.  

\begin{figure}[h]
\caption{Plots of $\nu \mapsto \Lambda_D(d=1;\nu,\alpha)$ (left panel) and $\nu \mapsto \Lambda_D(d=0;\nu,\alpha)$ (right panel) for three LoS values $\alpha \in \{.001,.05,.30\}$.}
\label{fig: LambdaD Plots}
\centering
\begin{tabular}{cc}
\includegraphics[width=.45\textwidth]{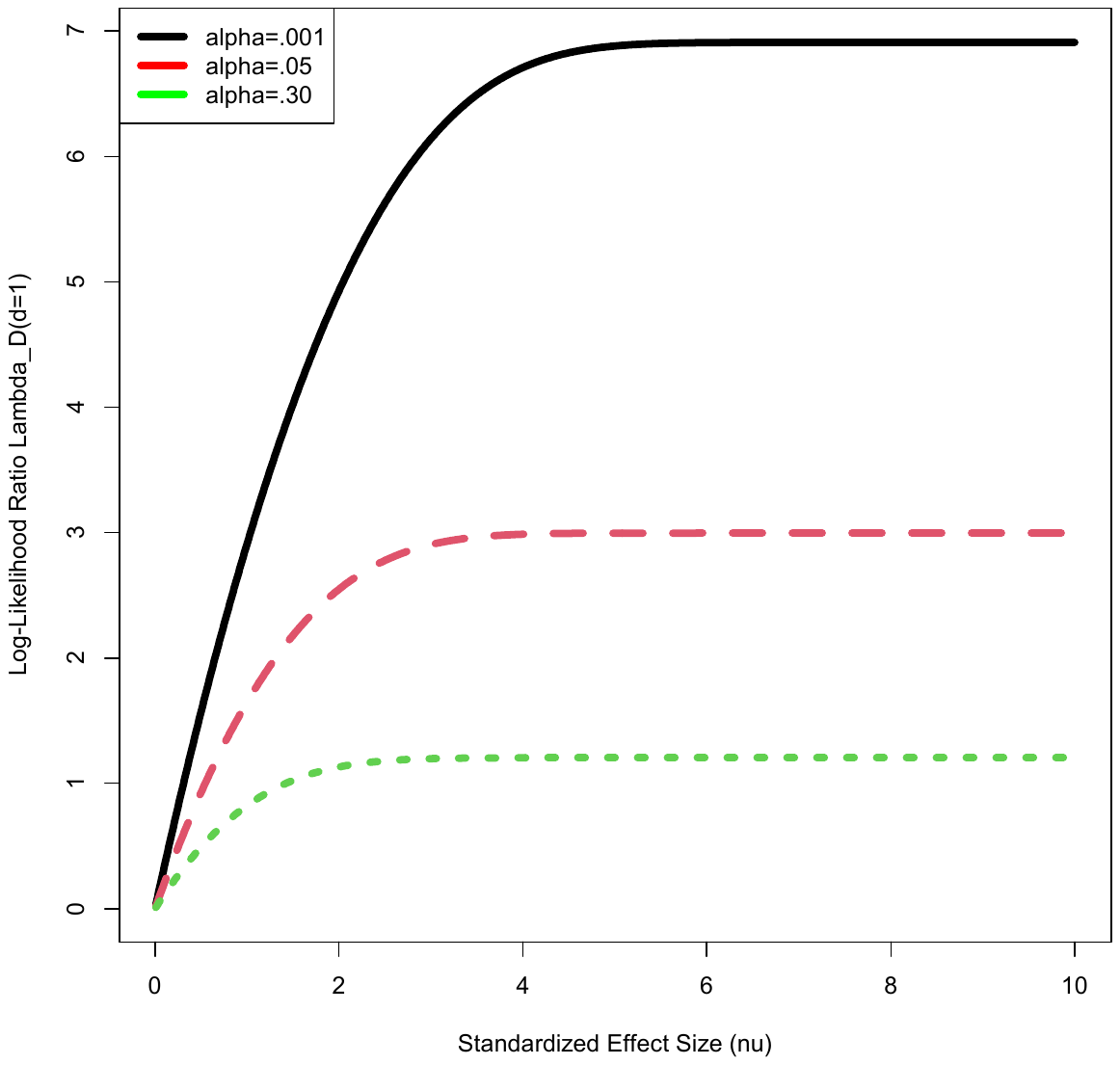} &
\includegraphics[width=.45\textwidth]{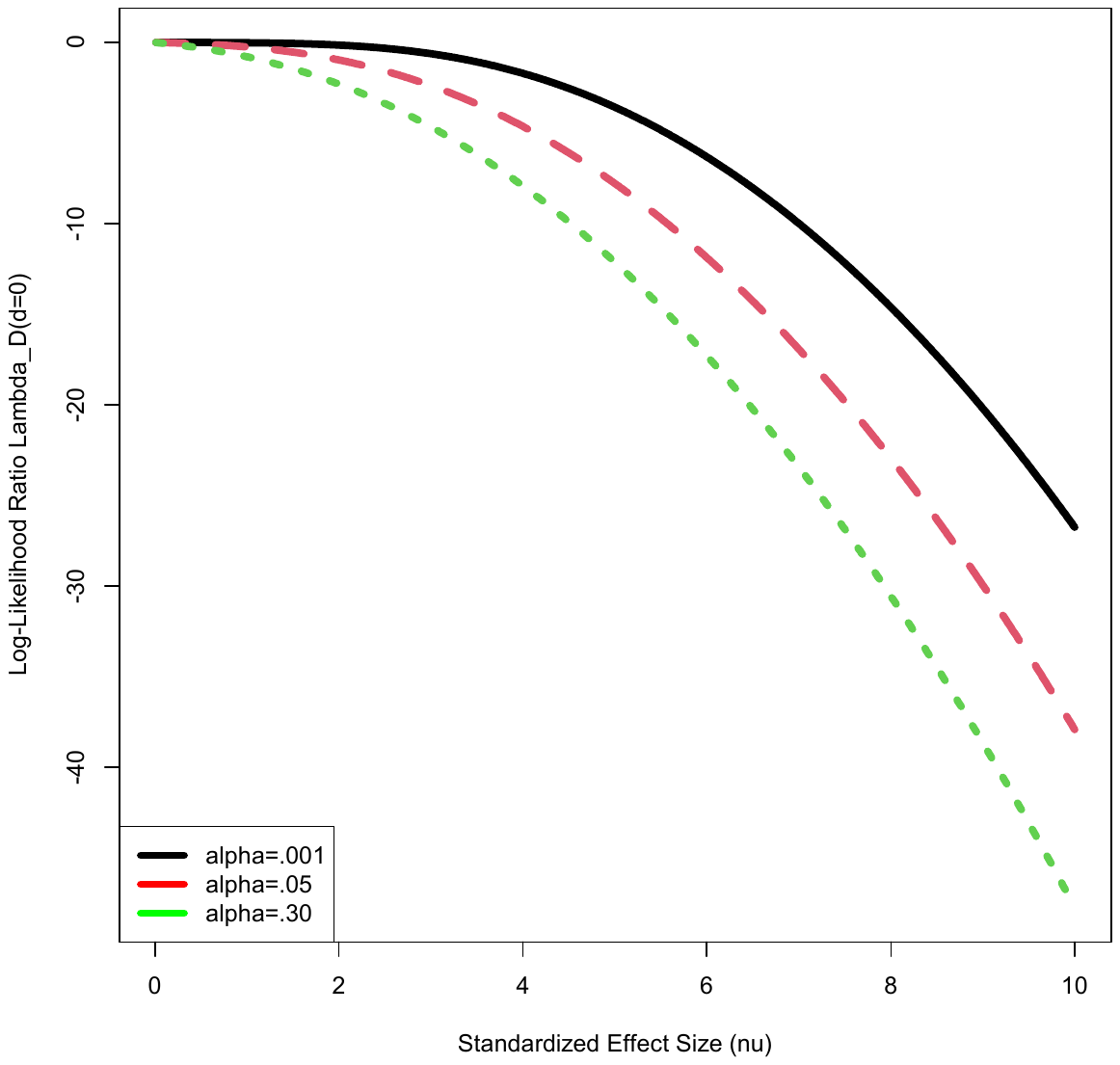}
\end{tabular}
\end{figure}

On the other hand, still for a fixed LoS $\alpha$, if the decision is $d = 0$, as in the case for Team 3, we note that as $\nu \in (0,\infty)$, then $\Lambda_D(d=0;\nu)$ decreases from 0 to $-\infty$. As such there is no finite lower limit, and the decision $d = 0$ becomes more informative towards $H_0$ as $\nu$ or $\theta_1$ increases. Recall that
$$\Lambda_D(d=0;\nu,\alpha) = \log\left[\frac{\Phi(z_\alpha - \nu)}{1-\alpha}\right].$$
Thus, when $0 < \alpha_1 < \alpha_2 < 1$, then $\Lambda_D(d=0;\nu,\alpha_1) > \Lambda_D(d=0;\nu,\alpha_2)$ for $\nu \in (0,\infty)$, implying that there is less information associated with $d=0$ decision (`fail to reject $H_0$') emanating from a smaller LoS value. Note that smaller LoS values will also lead to more chances of observing $d=0$. To visualize these behaviors of $\nu \mapsto \Lambda_D(d;\nu,\alpha)$ we plotted this function for three LoS values $\alpha \in \{.001,.05,.30\}$ in Figure \ref{fig: LambdaD Plots}.
As such, the lesson is that there are {\bf No Free Lunches} in the choice of the LoS value $\alpha$! {\bf The moral is that reporting only the value of $(d,\alpha)$ is insufficient to capture the full information available, so it behooves to accompany $(d,\alpha)$ with the value of $\Lambda_D(d;\theta_0,\theta_1,\sigma,n,\alpha)$.}

\section{On Meta Analysis}
\label{sec: Meta Analysis}

\subsection{Combining $p$-Values}
Let us go back to the information provided in Table \ref{pvalue and decision} where we are provided the $p$-value together with the standardized effect sizes $\nu$ for the four teams. In meta-analysis, we would like to combine these four $p$-values into one quantity so we could make one decision based on all the information provided by the four teams. How should we do this combining of $p$-values, and how do we make one global decision? We note that the issue of meta-analysis was not considered formally in \cite{pena2026search}, in particular, that paper did not address the question of how to combine the $p$-values or the decisions from several studies, though it addressed how to sequentially update our knowledge given newly-observed $p$-value or decision via a Bayesian framework.

Recall that, under $H_0$, each $P_j, j=1,2,3,4,$ has a standard uniform distributions and they are independent of each other. On the other hand, under $H_1$, the density function of $P_j$ is $\rho^\prime(p_j;\nu_j)$ where
$$\rho^\prime(p;\nu) = \exp\left\{\nu(z_p - \nu/2)\right\}.$$
As the goal is to decide between $H_0$ and $H_1$, we could therefore form the likelihood ratio statistic associated with $\mathbf{P} = (P_1,P_2,P_3,P_4)$, which will be
$$C(\mathbf{P};\mathbf{\nu}) = \prod_{j=1}^4 \rho^\prime(P_j;\nu_j) = 
\prod_{j=1}^4 \exp\left\{\nu_j (z_{P_j} - \nu_j/2)\right\} = \exp\left\{\sum_{j=1}^4 \nu_j (z_{P_j} - \nu_j/2)\right\}.$$
The associated log-likelihood ratio is
$$Q(\mathbf{P}) \equiv \log C(\mathbf{P};\mathbf{\nu}) = \sum_{j=1}^4 \nu_j (z_{P_j} - \nu_j/2) = \sum_{j=1}^4 \Lambda_{P_j}(P_j;\nu_j).$$
A test of $H_0$ versus $H_1$ could be based on $Q (\mathbf{P})$. An $\alpha$-level test would be of form $\delta(Q(\mathbf{P};\alpha) = I\{ Q(\mathbf{P}_ \ge q_\alpha \}$ where $q_\alpha$ is the $100(1-\alpha)$th quantile of the distribution of $Q(\mathbf{P})$ under $H_0$. As such,
given the observed $p_j$s, hence the observed $q_{obs} = Q(\mathbf{p}) = \log C(\mathbf{p};\mathbf{\nu})$, we could define a global meta-analytic $p$-value, denoted by $p_{meta}$, as the probability of observing values equal to or larger than $q_{obs}$ of $Q(\mathbf{P})$, when the $\mathbf{P}$ are IID standard uniform variables, i.e., under $H_0$. 

In general, the {\em exact} distribution of $Q(\mathbf{P})$ under $H_0$ and $H_1$ may not be easy to obtain. In the situation considered in Section \ref{sec: situation} where the $X_{ji}$s have normal distributions, we are able to obtain the {\em exact} distribution of $Q(\mathbf{P})$ under $H_0$. Under $H_0$, each $P_j, j=1,2,3,4,$ has a standard uniform distribution, so $1-P_j \sim U[0,1]$ as well. By the Inverse Sampling Theorem, $z_{P_j} = \Phi^{-1}(1-P_j), j=1,2,3,4,$ are IID standard normal variables. As a consequence, under $H_0$,
$$Q(\mathbf{P}) = \sum_{j=1}^4 \nu_j (z_{P_j} - \nu_j/2) = \sum_{j=1}^4 \Lambda_{P_j}(P_j;\nu_j) \sim N\left(\mu_Q = -\frac{1}{2} \sum_{j=1}^4  \nu_j^2, \sigma_Q^2 = \sum_{j=1}^4 \nu_j^2\right).$$
A meta-analytic $p$-value is therefore
$$p_{meta} = p_{meta}(\mathbf{p},\mathbf{\nu}) =  \Pr_0(Q(\mathbf{P}) > q_{obs}) = 1 - \Phi\left(\frac{q_{obs} + \frac{1}{2} \sum_{j=1}^4 \nu_j^2}{\sqrt{\sum_{j=1}^4 \nu_j^2}}\right),$$
with $q_{obs} = \sum_{j=1}^4 \nu_j (z_{p_j} - \nu_j/2)$. Straightforward simplification leads to the expression
$$p_{meta} = 1 - \Phi\left[\frac{\sum_{i=1}^4 \nu_i \Phi^{-1}(1-p_i)}{\sqrt{\sum_{i=1}^4 \nu_i^2} }\right]=  1 - \Phi\left[\frac{\sum_{i=1}^4 (\sqrt{n_i}/\sigma_i) \Phi^{-1}(1-p_i)}{\sqrt{\sum_{i=1}^4 ( n_i/\sigma_i^2 )} }\right],$$
an expression which does not involve the effect size $(\theta_1 - \theta_0)$. As a special case, when $n_i =n$ and $\sigma_i = \sigma$ for $i=1,2,3,4$, this simplifies to 
$$p_{meta} =  1 - \Phi\left[\frac{1}{\sqrt{4}} \sum_{i=1}^4 \Phi^{-1}(1 - p_i)\right].$$
We note that our resulting meta-analytic $p$-value is quite different from previous methods of combining $p$-values. In \cite{Held2025} some of the existing methods of combining $p$-values were compared, and these existing methods are enumerated in Table \ref{tab: methods of combining p-values}. Observe that all the methods in this table do not take into account possible differences in sample sizes or measurement error variances, in contrast to the definition of $p_{meta}$. However, see \cite{Xie01032011} which provides a unifying approach for meta-analyis through the notion of a confidence distribution. Our meta-analytic formula of combining $p$-values appears to be subsumed in the formulas (2.1) and (2.2) in \cite{Xie01032011} by setting their $G_c = 1 - \Phi$ and $F_0 = \Phi^{-1}$! More interestingly, our formula for $p_{meta}$ under the special case with $(n_i,\sigma_i^2) = (n,\sigma^2), i=1,2,3,4,$ is similar to that in \cite{stouffer1949adjustment}; see equation (3.2) in \cite{Xie01032011}.
\begin{table}[h]
\caption{Existing methods of combining $p$-values in meta-analysis based on $k$ independent studies as presented in \cite{Held2025}.}
\label{tab: methods of combining p-values}
\centering
\begin{tabular}{cc} \hline\hline
Method & Combined $p$-value (based on $k$ studies) \\ \hline\hline
Edgington & $p_E = \frac{1}{k!} \sum_{j=0}^{{\lfloor s \rfloor}} (-1)^j {k \choose j} (s-j)^k,$ \ \mbox{with}\  $s = \sum_{j=1}^k p_j$ \\ \hline
Fisher & $p_F = \Pr\{\chi_{2k}^2 > f\}$ \ \mbox{with}\  $f = -2\sum_{i=1}^k \log(p_i)$ \\ \hline
Pearson & $p_P = \Pr\{\chi_{2k}^2 \le g\}$ \ \mbox{with}\  $g = -2\sum_{i=1}^k \log(1-p_i)$ \\ \hline
Tippett & $p_T =  1 - (1 - \min(p_1,p_2,\ldots,p_k))^k$ \\ \hline
Wilkinson & $p_W = [\max(p_1,p_2,\ldots,p_k)]^k$ \\ \hline\hline
\end{tabular}
\end{table}

A global decision about $H_0$ versus $H_1$ based on $p_{meta}$ could be made by specifying a global LoS $\alpha_{global}$, say $\alpha_{global} = .05$, and `to reject $H_0$' if $p_{meta} \le \alpha_{global}$; otherwise, `fail to reject $H_0$'.
We mention that a computational approach to approximating $p_{meta}$, which may be a suitable way to proceed in general when the null distribution of $Q(\mathbf{P})$ is hard-to-obtain, is to simply generate $B\ (\mbox{say}\ B = 10,000)$ realizations of $Q(\mathbf{P})$, denoted by $q_1, q_2, \ldots,q_B$, by generating the $P_j$s according to a standard uniform distribution. The `bootstrapped' $p_{meta}$-value could then be defined as
$$p_{meta,boot} = \frac{1}{B} \sum_{b=1}^B I\{q_b \ge q_{obs}\}.$$

In the situation provided in Section \ref{sec: situation}, we obtain $q_{obs} = 4.2286$ and $p_{meta} = .000744$, so if $\alpha_{global} = .05$, the meta-analytic decision about $H_0$ and $H_1$ is to reject $H_0: \theta = 0$ and instead accept $H_1: \theta = \theta_1 = 20$. An implementation of the computational approach, based on $B = 100,000$ replications, yielded $p_{meta,boot} = .00079$, which closely agrees with the theoretical value. We note that this meta-analytic $p$-value is much-smaller than the individual observed $p$-values. For the five methods enumerated in Table \ref{tab: methods of combining p-values}, we obtain the combined values:
$p_E = .00234$, $p_F = .00139$, $p_P = .0000955$, $p_T = .07763$, and $p_W = .0000656$. We recognize that these five methods appear to be nonparametric approaches of combining $p$-values as there are no distributional assumptions imposed, whereas the $p_{meta}$ formula was derived under the normality assumption for the observations of each of the four teams. It would be interesting in the future to perform systematic studies of these different methods of combining $p$-values.

However, one may wonder if this meta-analytic $p_{meta}$-value is plausible as it is much-smaller compared to the individually observed $p$-values. To see that this is indeed plausible, suppose that we actually possessed all the $n_i$s, $\sigma_i$s, and $\bar{X}_i$s (note that by the Sufficiency Principle (cf., \cite{CB:2001}) it suffices to just have the sample means). Assuming for now that the parameter of interest $\theta \in \Theta = \Re$, we could obtain the best (minimum variance) linear unbiased estimator of $\theta$, which is the weighted estimator
$$\tilde{\theta} = \sum_{i=1}^4 w_i \bar{X}_i$$
with the weights being
$$w_i = \frac{(n_i/\sigma_i^2)}{\sum_{j=1}^4 (n_j/\sigma_j^2)}, i=1,2,3,4.$$
The distribution of $\tilde{\theta}$ is $N(\theta, [\sum_{i=1}^4 (n_i/\sigma_i^2)]^{-1})$. A test of $H_0$ versus $H_1$ could be based on $\tilde{\theta}$, which rejects $H_0$ when $\tilde{\theta}$ is large, and so, given the observed value of $\tilde{\theta}$, which will be $\tilde{\theta}_{obs} = \sum_{i=1}^4 w_i \bar{x}_i$, we are able to obtain a global $p$-value given by
$$p_{global} = 1 - \Phi\left\{\frac{\tilde{\theta}_{obs} - \theta_0}{\sqrt{\frac{1}{\sum_{i=1}^4 (n_i/\sigma_i^2)}}}\right\}.$$
Based on the information in Table \ref{profiles of teams}, we find that
$\tilde{\theta}_{obs} =  14.25689$ and $p_{global} =  0.000743$, which is very much in agreement with the $p_{meta}$ obtained earlier. In fact, it can be shown, but we leave it as an exercise for the reader to prove, that $p_{meta} = p_{global}$. As a hint, a direct route of proving this identity is to show that
$$\frac{q_{obs} + \frac{1}{2} \sum_{j=1}^4 \nu_j^2}{\sqrt{\sum_{j=1}^4 \nu_j^2}} = \frac{\tilde{\theta}_{obs} - \theta_0}{\sqrt{\frac{1}{\sum_{i=1}^4 (n_i/\sigma_i^2)}}}$$
starting from the left quantity in the above equation.
As such, the method of meta-analytically combining the $p$-values via the $p_{meta}$ formula {\em coincides} with how we would have pooled all the raw data to come up with a global $p$-value, hence $p_{meta}$ is a {\em principled and formally justifiable} meta-analytic procedure. 

As discussed in Section \ref{sec: resolution}, it is not enough to just report the $p$-value. So this should be the case as well with the meta-analytic $p_{meta}$-value. It must be accompanied by $\log \rho_{P_{meta}}^\prime(p_{meta};\mathbf{\nu})$, where $\alpha \mapsto \rho_{P_{meta}}^\prime(\alpha;\mathbf{\nu})$ is the density function of $P_{meta}$ under $H_1$. Interestingly, it can be shown, but again left as an exercise for the reader, that 
$$\Lambda_{P_{meta}}(\alpha;\mathbf{\nu}) = \log \rho_{P_{meta}}^\prime(\alpha;\mathbf{\nu}) = \sqrt{\sum_{i=1}^4 \nu_i^2} \left[z_{\alpha} - \frac{1}{2} \sqrt{\sum_{i=1}^4 \nu_i^2} \right].$$
Evaluating the value of this function at $\alpha = p_{meta} =  .000744$, we obtain $\Lambda_{P_{meta}}(.000744;\mathbf{\nu}) = \log \rho_{P_{meta}}^\prime(.000744;\mathbf{\nu}) = 4.227831$. This should accompany the value of $p_{meta} = .000744$, and its large magnitude indicates that the observed $p_{meta} = .000744$ provides very strong support for $H_1: \theta = \theta_1 = 20$ relative to those based on the individual $(p,\Lambda_P(p))$-values of each of the four teams.

\subsection{Combining Decisions}
Next, consider the situation where for each of the teams we only know the decision $d$ based on an LoS $\alpha$ and the power $\pi(\nu,\alpha) = 1 - \Phi(z_\alpha - \nu)$ of the test. How should we combine these information from all the teams to obtain a global or meta-analytic decision $d_{meta}$ about $H_0$ versus $H_1$? Recall that we know the distribution of $D$ under $H_0$ and under $H_1$, which are:
$$D|{H_0} \sim Ber(\alpha) \quad \mbox{and} \quad D|{H_1} \sim Ber(\pi(\nu,\alpha)).$$
Given the observed $(d_i,\alpha_i,\pi_i \equiv \pi(\nu_i,\alpha_i)), i=1,2,3,4,$ we could obtain the associated log-likelihood ratio which is 
$$\Lambda(\mathbf{D},\mathbf{\nu},\mathbf{\alpha}) = \sum_{i=1}^4 D_i \log\left[\frac{\pi_i}{1-\pi_i} \frac{1-\alpha_i}{\alpha_i}\right] + \sum_{i=1}^4 \log\left[\frac{1-\pi_i}{1-\alpha_i}\right].$$
A test of $H_0$ versus $H_1$ rejects $H_0$ if $\Lambda(\mathbf{D},\mathbf{\nu},\mathbf{\alpha})$ is large. 
The null distribution of $\Lambda(\mathbf{D},\mathbf{\nu},\mathbf{\alpha})$ is a weighted sum of independent Bernoulli variables together with a location shift.
We are able to obtain its null mean and variance which are
$$E_0[\Lambda(\mathbf{D},\mathbf{\nu},\mathbf{\alpha})] = 
\sum_{i=1}^4 \alpha_i \log\left[\frac{\pi_i}{1-\pi_i} \frac{1-\alpha_i}{\alpha_i}\right] + \sum_{i=1}^4 \log\left[\frac{1-\pi_i}{1-\alpha_i}\right];$$
$$Var_0[\Lambda(\mathbf{D},\mathbf{\nu},\mathbf{\alpha})] = 
\sum_{i=1}^4 \alpha_i (1-\alpha_i) \left\{\log\left[\frac{\pi_i}{1-\pi_i} \frac{1-\alpha_i}{\alpha_i}\right]\right\}^2.$$
A meta-analytic $p$-value based on $(\mathbf{d},\mathbf{\nu},\mathbf{\alpha})$ could then be defined via
$$p_{meta}^*(\mathbf{d};\mathbf{\nu},\mathbf{\alpha}) = 1 - G_0\left[ \left( \frac{\sum_{i=1}^4 (d_i-\alpha_i) \log\left[\frac{\pi_i}{1-\pi_i} \frac{1-\alpha_i}{\alpha_i}\right]}{\sqrt{\sum_{i=1}^4 \alpha_i (1-\alpha_i) \left\{\log\left[\frac{\pi_i}{1-\pi_i} \frac{1-\alpha_i}{\alpha_i}\right]\right\}^2}} \right)^{-} \right],$$
where $G_0(\cdot)$ is the null distribution of 
$$T(\mathbf{D};\mathbf{\nu},\mathbf{\alpha}) = \frac{\Lambda(\mathbf{D},\mathbf{\nu},\mathbf{\alpha}) - E_0[\Lambda(\mathbf{D},\mathbf{\nu},\mathbf{\alpha})]}{\sqrt{Var_0[\Lambda(\mathbf{D},\mathbf{\nu},\mathbf{\alpha})]}},$$
and $G_0(z^{-}) = \lim_{v \uparrow z} G_0(v).$
Note that we added a superscript of `$^*$' in $p_{meta}^*$ to differentiate from the $p_{meta}$ based on the $p$-values. An $\alpha_{global}$-level meta-analytic decision for $H_0$ versus $H_1$ is then given by
$$D_{meta} =  I\{p_{meta}^*(\mathbf{D};\mathbf{\nu},\mathbf{\alpha}) \le \alpha_{global}\} = I\{T(\mathbf{D};\mathbf{\nu},\mathbf{\alpha}) \ge G_0^{-1}(1 - \alpha_{global})\}.$$

{Note that $G_0$ is a discrete distribution, which also makes $P_{meta}^*$ a discrete variable. We could adopt the notion of {\em randomized} $P$-values (cf., \cite{PenHabWu11,HabPen11}) to make things fully accurate in this situation where $G_0$ is discrete, but for simplicity, though allowing some imprecision, in this pedagogical paper we do not do so.} If, instead of just four teams, there were more teams (say at least 30 teams), then $G_0(\cdot)$ maybe approximated by the standard normal distribution $\Phi(\cdot)$, by appealing to the Central Limit Theorem. In our case, there are just four teams, so we could approximate $G_0$ via a computational approach where we generate $B$ times $\mathbf{d}_b = (d_{b1},d_{b2},d_{b3},d_{b4})$ with $d_{bi}$ a realization of $D_{bi} \sim Ber(\alpha_i)$ for $i=1,2,3,4$, and then for the $b$th replicate we compute $t_b = T(\mathbf{d}_b)$. The empirical distribution function of $\{t_b, b=1,2,\ldots,B\}$, denoted by $\hat{G}_0(\cdot)$, will approximate $G_0(\cdot)$. Similarly, if we generate $d_{bi}$ as a realization of $D_{bi} \sim Ber(\pi_i(\nu_i,\alpha_i))$, then the empirical distribution function of $\{t_b, b=1,2,\ldots,B\}$, denoted by $\hat{G}_1(\cdot)$, will approximate $G_1(\cdot)$, the distribution of $T(\mathbf{D})$ under $H_1$. 

We implemented this computational approach for the situation in Table \ref{pvalue and decision}. The observed $T$-value was $t_{obs} = 5.6546$, while the estimate of the global $p$-value $p_{meta}^*$ based on $B=100,000$ replications was 0.00108. If we had approximated $G_0$ by a standard normal distribution, we would have gotten the estimate of $7.81 \times 10^{-9}$ which would be very misleading since the null distribution of $T$ is a very right-skewed discrete (supported on at most $2^4=16$ points) distribution based on the result of the computational approach. This meta-analytic result implies that by combining the four decisions, if a global LoS value of $\alpha_{global} = 0.05$ is chosen, then $H_0$ should be rejected in the situation considered, that is, we have $d_{meta} = 1$.

Again, we would like to accompany the meta-analytic decision $d_{meta}$ by a measure of its trustworthiness. As discussed earlier, this trust measure will be
$$\Lambda_{D_{meta}}(d_{meta};\alpha_{global}) =
d_{meta} \log\left(\frac{\pi_{global}}{1-\pi_{global}} \frac{1-\alpha_{global}}{\alpha_{global}}\right) + \log\left(\frac{1-\pi_{global}}{1 - \alpha_{global}}\right),$$
where $\pi_{global}$ is the probability, under $H_1$, that $D_{meta} = 1$. {We point out that formula above will be accurate if we had used a randomized $p_{meta}$, but since we did not, there is some slight inaccuracy as $\alpha_{global}$ need not actually be the value of the Type 1 error probability of the test function!} Ignoring this slight inaccuracy, if we had obtained estimates $\hat{G}_0(\cdot)$ and $\hat{G}_1(\cdot)$ of $G_0(\cdot)$ and $G_(\cdot)$, respectively, via the computational/bootstrap approach described above, then we could approximate $\pi_{global}$ by
$$\hat{\pi}_{global} = 1 - \hat{G}_1\left[\hat{G}_0^{-1}(1 - \alpha_{global})\right].$$
Note that both $\hat{G}_0(\cdot)$ and $\hat{G}_1(\cdot)$ are step-functions, being both discrete distributions. We could then use this value to obtain an approximation of $\Lambda_{D_{meta}}(d_{meta};\alpha_{global})$, which will then accompany the value of $d_{meta}$.

Implementing the computational approach described above with $B = 100,000$ replications, we obtain $p_{meta}^* =  .0013$, $d_{meta} = 1$ for $\alpha_{global} = .05$, and $\Lambda_{D_{meta}}(d_{meta}=1;\mathbf{\nu},\mathbf{\alpha}) = 2.9113$. As such, the meta-analytic decision of $d_{meta} = 1$, that is, `reject $H_0$', based on combining the four decisions, will be more trustworthy than each of the three `reject $H_0$' decisions from Team 1, Team 2, and Team 4, since $\Lambda_{D_{meta}}(d_{meta}=1;\mathbf{\nu},\mathbf{\alpha}) = 2.9113$ is larger than the individual $\Lambda_D(d=1)$ from each of these three teams, though quite close to the Team 2 value of $\Lambda_{D_2}(d_2=1;\nu_2,\alpha_2) = 2.8698$. Recall that Team 3, using an LoS value of $\alpha_3 = .01$, failed to reject $H_0$ so had $d_3 = 0$, and this may have dampened the degree of trustworthiness of the meta-analytic decision of $d_{meta} = 1$. On the other hand, if we had used a global LoS of $\alpha_{global} = .01$, we will still have $d_{meta} = 1$ since $p_{meta}^* = .00103 < .01$, and in this case we will have the much-higher trust measure of $\Lambda_{D_{meta}}(d_{meta} = 1;\mathbf{\nu},\mathbf{\alpha}) =  4.5207$ for the meta-analytic decision of `reject $H_0$'.

\subsection{Remarks on Meta-Analysis}

We offer some remarks when performing meta-analysis. First, it is not sufficient to just possess the $p$-values from each of the different studies, as seems to be what is happening in practice. It is important to also possess the $\rho^\prime(p)$-values from each of the studies. The same holds true if one wants to combine `reject $H_0$' or `fail-to-reject $H_0$' decisions from several studies. One must accompany these decisions by the LoS values used, as well as the powers of the performed tests. In the literature, it seems that meta-analysis is just performed by combining the $p$-values (see the existing formulas for combining $p$-values in Table \ref{tab: methods of combining p-values}), but we believe that without the knowledge of the $\rho^\prime(p)$ values, there is something that will be amiss or missing. 

One may also ask whether it is more informative to keep track of $(p_i,\rho_i^\prime(p_i))$ values versus $(d_i,\pi_i,\alpha_i)$ values. Based on the developments above, it would appear that it is more informative to do the former. Note that given the $(p_i,\rho_i^\prime(p_i))$, we could recover the decisions $d_i$s for given $\alpha_i$s, but not the other way around. Thus, it may be a worthy advice to statisticians and scientific researchers to also report $(p,\rho^\prime(p))$, instead of just $(d,\pi,\alpha)$ of a study, because of the potential eventuality that the result could be used in a meta-analysis of several studies.

\section{Concluding Remarks}
\label{sec: Conclusions}

In this pedagogical paper, we followed the footsteps of the late-Professor D.\ Basu's penchant for simple, possibly contrived, and hypothetical examples, to demonstrate the shortcomings of the use of $p$-values and decisions arising from statistical testing hypothesis, and to propose a way to enhance their use and reporting. In particular, we addressed the situation where researchers may choose their own level of significance ($\alpha$), instead of being straight-jacketed to using the conventional values of $\alpha = .05$, or, in some cases, $\alpha \in \{.01, .10\}$. See also the paper \cite{WasSchLaz19} paper with the provocative title of ``Moving to a World Beyond $p \le 0.05$.'' The proposals to accompany the $p$-value with the value of $\Lambda_P(p)$ or a decision $d$ from a test function with $(\Lambda_D(d),\alpha)$ provide measures of the quality of the observed $p$-value and the observed decision $d$, with potential implications regarding the reproducibility and replicability of scientific studies, which has been of much concern recently. See, for instance, the National Academy of Sciences, Engineering and Medicine (NASEM) document on reproducibility and replicability \cite{NASReport2019} of scientific research.
In addition, the framework allows for a seemingly-novel, principled, and formally-justifiable procedure of combining $p$-values or decisions in meta-analysis to obtain a global $p$-value or a global decision based on the results of several studies. We point out that the specific procedures described could be adapted to more general situations, e.g., non-normal distributions or even discrete models but with randomized $p$-values (see \cite{pena2026search}, though the meta-analytic procedures presented were not considered in that paper). We hope that the contributions of this paper will provide more understanding and enlightenment about $p$-values and statistical hypothesis testing, as well as offer new ideas for meta-analysis.

\section*{Use of AI Statement}

Artificial Intelligence (AI) agents were {not} used to obtain technical results nor in the writing of the manuscript. However, ChatGPT and other AI agents were used to perform some literature searches and to obtain some {\tt bibtex} information. But, after the second version, ChatGPT was asked to make some comments and to check the manuscript, and it did find two (minor) errors and it also pointed out that with discrete test functions, the Type 1 error probability need {\em not} be the LoS! ChatGPT's corrections and comments were addressed in this third version. 

\section*{Funding Statement}

The research was performed while the author was partly supported by NIH/NCI Grant 1R21CA281729-01A1 awarded to Principal Investigator Professor M.\ Pe\~na of the Department of Biological Sciences at the University of South Carolina.

\section*{Acknowledgements}

The author thanks Professors Zhiling Gu, Kristin Hall, Xianzheng Huang, and Shanghong Xie, and PhD student Brian Harrold, who are all in the Department of Statistics, University of South Carolina, and Professor Mark Ramos of the College of Health and Human Development, Pennsylvania State University, for engaging with the author when he  presented a Basu-like situation demonstrating that something is amiss when only the $p$-value is reported.

\bibliography{References}

@book{Fish:1925,
  title={Statistical methods for research workers},
  author={Fisher, Ronald Aylmer},
  edition={1st},
  year={1925},
  publisher={Oliver and Boyd},
  address={Edinburgh}
}

@article{Ghosh2002,
author={J.K. Ghosh},
title={Debabrata {B}asu: A Brief Life-Sketch},
journal={Sankh{\-y}a: The Indian Journal of Statistics, Series A (1961-2002)},
year={2002},
volume={64},
number={3}
}

@book{stouffer1949adjustment,
  author = {Stouffer, Samuel A. and Suchman, Edward A. and DeVinney, Leland C. and Star, Shirley A. and Williams, Robin M. Jr.},
  title = {The American Soldier: Adjustment During Army Life},
  series = {Studies in Social Psychology in World War II, Vol. 1},
  year = {1949},
  publisher = {Princeton University Press},
  address = {Princeton, NJ},
  pages = {xii, 599},
  note = {Part of the four-volume set on The American Soldier; data collected by the Research Branch, Information and Education Division, U.S. Army, during World War II.},
  url = {https://archive.org/details/americansoldiera0000samu}
}

@article{Xie01032011,
author = {Xie, Minge and Singh, Kesar and Strawderman, William E.},
title = {Confidence Distributions and a Unifying Framework for Meta-Analysis},
journal = {Journal of the American Statistical Association},
volume = {106},
number = {493},
pages = {320--333},
year = {2011},
publisher = {Taylor \& Francis},
doi = {10.1198/jasa.2011.tm09803},

URL = { 
    
        https://doi.org/10.1198/jasa.2011.tm09803

},
eprint = {       https://doi.org/10.1198/jasa.2011.tm09803
}
}

@article{Held2025,
  author = {Held, Leonhard and Hofmann, Felix and Pawel, Samuel},
  title = {A comparison of combined p-value functions for meta-analysis},
  journal = {Research Synthesis Methods},
  volume = {16},
  number = {5},
  pages = {758--785},
  year = {2025},
  month = {06},
  doi = {10.1017/rsm.2025.26},
  url = {https://doi.org/10.1017/rsm.2025.26},
  publisher = {Wiley-Blackwell Publishing, Inc.},
  note = {Open Access under Creative Commons Attribution 4.0 License}
}

@article{Mayo2022Statistical,
  author    = {Deborah G. Mayo and David J. Hand},
  title     = {Statistical significance and its critics: practicing damaging science, or damaging scientific practice?},
  journal   = {Synthese},
  volume    = {200},
  number    = {3},
  pages     = {224},
  year      = {2022},
  doi       = {10.1007/s11229-022-03692-0},
  url       = {https://link.springer.com/article/10.1007/s11229-022-03692-0}
}

@article{Bak16,
author={Monya Baker},
title={Statisticians issue warning on $P$ values},
journal={Nature},
volume={531},
year={2016},
pages={151}
}

@article{Nuz15,
author={Regina Nuzzo},
title={Fooling Ourselves},
journal={Nature},
volume={256},
year={2015},
pages={182--185}
}

@article {KufWal19,
    AUTHOR = {Todd A.\ Kuffner and Stephen G.\ Walker},
     TITLE = {Why are $p$-{V}alues {C}ontroversial?},
   JOURNAL = {The American Statistician},
  FJOURNAL = {The American Statistician},
    VOLUME = {73},
      YEAR = {2019},
     PAGES = {1--3},
}

@book{NASReport2019,
author={{National Academies of Sciences, Engineering, and Medicine}},
title={Reproducibility and {R}eplicability in {S}cience},
year={2019},
publisher={The National Academies Press},
address={Washington, DC},
DOI={10.17226/25303},
URL={https://www.nap.edu/catalog/25303/reproducibility-and-replicability-in-science}
}

@article{WasSchLaz19,
author={Ronald L. Wasserstein and Allen L. Schirm and Nicole A. Lazar},
title={Moving to a {W}orld {B}eyond ``$p < 0.05$''},
year={2019},
journal={The American Statistician},
volume={73},
pages={1--19},
doi={10.1080/00031305.2019.1583913},
url={https://doi.org/10.1080/00031305.2019.1583913}
}

@article{Ion05,
author={Ioannidis, JPA},
year={2005},
title={Why Most Published Research Findings Are False},
journal={PLOS Medicine},
volume={2},
number={8},
url={https://doi.org/10.1371/journal.pmed.0020124}
}

@book{CB:2001,
  title={Statistical inference},
  author={Casella, George and Berger, Roger L},
  edition={2nd},
  year={2001},
  publisher={Cengage Learning}
}

@book{Plumper_Neumayer_2026,
    author = {Thomas Plumper and Eric Neumayer},
    title = {The Credibility Crisis in Science: Tweakers, Fraudsters, and the Manipulation of Empirical Results},
    publisher = {The MIT Press, Cambridge, Massachussetts},
    year = {2026}
}

@article{McSGalGelRobTac19,
author={Blakeley B. McShane and David Gal and Andrew Gelman and Christian Robert and Jennifer L. Tackett},
year={2019},
title={Abandon Statistical Significance}, 
journal={The American Statistician}, 
volume={73:sup1}, 
pages={235--245}, 
doi={DOI: 10.1080/00031305.2018.1527253}
}

@article{McShane_Gal_2017,
author = {Blakeley B. McShane and David Gal},
title = {Statistical Significance and the Dichotomization of Evidence},
journal = {Journal of the American Statistical Association},
volume = {112},
number = {519},
pages = {885--895},
year = {2017},
publisher = {Taylor \& Francis},
doi = {10.1080/01621459.2017.1289846},


URL = { 
    
        https://doi.org/10.1080/01621459.2017.1289846
    
    

},
eprint = { 
    
        https://doi.org/10.1080/01621459.2017.1289846
    
    

}

}

@article{Gre19,
author={Sander Greenland},
year={2019},
title={Valid $P$-Values Behave Exactly as They Should: Some Misleading Criticisms of $P$-Values and Their Resolution With $S$-Values}, 
journal={The American Statistician}, 
volume={73:sup1}, 
pages={106--114}, 
dpi={DOI: 10.1080/00031305.2018.1529625}
}

@article{WasLaz16,
author={Ronald Wasserstein and Nicole Lazar},
title={Editorial: The {ASA} Statement on $p$-Values: Context, Process and Purpose},
journal={The American Statistician},
volume={70},
year={2016},
pages={129--133}
}

@article{TraMar15,
author={David Trafimow and Michael Marks},
title={Editorial},
journal={Basic and Applied Social Psychology},
volume={37},
year={2015},
pages={1--2}
}

@article{NeyPea33,
author={J. Neyman and E. S. Pearson},
title={On the problem of the most efficient tests of statistical hypotheses},
journal={Phil. Trans. R. Soc. Ser. A},
volume={231},
year={1933},
pages={289--337}
}

@article{SzuIoa17,
title={When {N}ull {H}ypothesis {S}ignificance {T}esting is {U}nsuitable for {R}esearch: {A} {R}eassessment},
author={Szucs, Denes and Ioannidis, John},
journal={Frontiers of Human Neuroscience},
year={2017},
volume={11},
pages={390},
doi={10.3389/fnhum.2017.00390}
}

@article{pena2026search,
  author    = {Pe\~{n}a, Edsel A.},
  title     = {Search for truth through data: {NP} decision processes, {ROC} functions, {P}-Functionals, knowledge updating, and sequential learning},
  journal   = {SciEnggJ},
  year      = {2026},
  volume    = {19},
  number    = {2},
  pages     = {371--405},
  url       = {https://scienggj.org/}
}

@book{ziliak2008cult,
  title     = {The Cult of Statistical Significance: How the Standard Error Costs Us Jobs, Justice, and Lives},
  author    = {Ziliak, Stephen T. and McCloskey, Deirdre N.},
  year      = {2008},
  publisher = {University of Michigan Press},
  address   = {Ann Arbor, MI},
  isbn      = {9780472070077}
}

@article {PenHabWu11,
    AUTHOR = {Pe\~{n}a, Edsel A. and Habiger, Joshua D. and Wu, Wensong},
     TITLE = {Power-enhanced multiple decision functions controlling
              family-wise error and false discovery rates},
   JOURNAL = {Ann. Statist.},
  FJOURNAL = {The Annals of Statistics},
    VOLUME = {39},
      YEAR = {2011},
    NUMBER = {1},
     PAGES = {556--583},
      ISSN = {0090-5364},
   MRCLASS = {62F03 (62J15)},
  MRNUMBER = {2797856},
MRREVIEWER = {Narinder Kumar},
       DOI = {10.1214/10-AOS844},
       URL = {https://doi.org/10.1214/10-AOS844},
}

@article {HabPen11,
    AUTHOR = {Habiger, Joshua D. and Pe\~{n}a, Edsel A.},
     TITLE = {Randomised {$P$}-values and nonparametric procedures in
              multiple testing},
   JOURNAL = {J. Nonparametr. Stat.},
  FJOURNAL = {Journal of Nonparametric Statistics},
    VOLUME = {23},
      YEAR = {2011},
    NUMBER = {3},
     PAGES = {583--604},
      ISSN = {1048-5252},
   MRCLASS = {62J15 (62C12 62G10 62P10)},
  MRNUMBER = {2836278},
       DOI = {10.1080/10485252.2010.482154},
       URL = {https://doi.org/10.1080/10485252.2010.482154},
}
\bibliographystyle{plain}

\end{document}